\documentclass[reqno,12pt,letterpaper]{amsart}
\usepackage{amsmath,amsxtra,amssymb,latexsym, amscd,amsthm}
\usepackage[pdftex,pdfpagelabels,hidelinks]{hyperref}
\usepackage{xcolor}
\usepackage[utf8]{inputenc}
\usepackage[mathscr]{eucal}
\usepackage{mathrsfs}
\usepackage{varioref}
\usepackage{enumerate,array}

\newif\ifshowchanges
\showchangestrue
\definecolor{revisionred}{RGB}{200,0,0}

\renewcommand{\baselinestretch}{1.25}

\newtheorem {theorem}{Theorem}[section]
\newtheorem {corollary}[theorem]{Corollary}
\newtheorem {lemma}[theorem]{Lemma}

\newtheorem {proposition}[theorem]{Proposition}

\theoremstyle{definition}
\newtheorem {definition}[theorem]{Definition}
\newtheorem {remark}[theorem]{Remark}
\newtheorem {example}[theorem]{Example}

\def\ees{{\accent"5E e}\kern-.385em\raise.2ex\hbox{\char'23}\kern-.08em}
\def\EES{{\accent"5E E}\kern-.5em\raise.8ex\hbox{\char'23 }}
\def\ow{o\kern-.42em\raise.82ex\hbox{
\vrule width .12em height .0ex depth .075ex \kern-0.16em \char'56}\kern-.07em}
\def\OW{O\kern-.460em\raise1.36ex\hbox{
\vrule width .13em height .0ex depth .075ex \kern-0.16em \char'56}\kern-.07em}

\allowdisplaybreaks[2]
\title{On the stability and robust stability of subanalytic subgradient systems}

\author{HO{A}NG PHI-D{U}NG$^\dag$}
\address{$^\dag$ Department of Mathematics - Faculty of Fundamental Sciences,
\newline \indent  Posts and Telecommunications Institute of Technology,
\newline \indent 
96A Tran Phu St., Ha Dong District, Hanoi, Vietnam}
\email{dunghp@ptit.edu.vn}

\author{HONG-DUC NGUYEN$^\ddag$}
\address{$^\ddag$TIMAS, Thang Long University, Nghiem Xuan Yem, Hanoi, Vietnam}
\email{duc.nh@thanglong.edu.vn}

\thanks{An earlier version of this work is available as
\href{https://arxiv.org/abs/2612.21310}{arXiv:2612.21310}.
The authors were supported by the Vietnam National Foundation
for Science and Technology Development (NAFOSTED) under grant number
101.04-2024.09.}



\hypersetup{pdftitle={On the stability and robust stability of subanalytic subgradient systems},
  pdfauthor={Hoang Phi-Dung and Hong-Duc Nguyen}}

\begin{document}
\lefthyphenmin=3\relax
\righthyphenmin=3\relax

\begin{abstract}
We study the local stability of subgradient flows generated by finite-valued, locally
semiconvex subanalytic functions on $\mathbb{R}^n$. We characterize Lyapunov stability and
asymptotic stability of an equilibrium by local minimality and strict local minimality,
respectively. Our main result determines the exact robustness radius for perturbations
that are measurable in time, locally Lipschitz in the state uniformly in time, and
bounded in norm by a multiple of the distance to the equilibrium. The uniform
Lyapunov, local asymptotic, and local exponential stability radii coincide with the
positive part of the lower quadratic growth modulus. In particular, the radius is
unchanged when constant matrix perturbations are replaced by arbitrary measurable
time-dependent linear perturbations or nonlinear perturbations in the stated class.
We derive exact slope moduli, identify the corresponding strong metric subregularity
modulus, and obtain uniform exponential and finite-length estimates below the
robustness threshold. A tangency characterization connects the radius with the local
geometry of the objective function. Examples illustrate the behavior at the
threshold and applicability to nonsmooth, nonconvex systems.
\end{abstract}

\maketitle

\section{Introduction}\label{sec:intro}

We investigate the extent to which the stability of subgradient systems can be
determined by the local geometry of their generating functions. Throughout the paper,
unless otherwise stated, $f:\mathbb{R}^n\to\mathbb{R}$ is a locally semiconvex subanalytic function,
$\partial f$ is its limiting subdifferential, and $a$ is a critical point, that is,
$0\in\partial f(a)$. We consider the perturbed subgradient system
\begin{equation}\label{eq:intro-system}
  0\in \dot x(t)+\partial f(x(t))+p(t,x(t)),\qquad x(t_0)=x_0,
\end{equation}
where $p$ is measurable in time and locally Lipschitz in the state with Lipschitz
constants uniform in time (outside a null set). The size of the perturbation is
controlled by
\begin{equation}\label{eq:intro-bound}
 \|p(t,x)\|\le\eta\|x-a\|\qquad
 \text{for a.e.\ }t\ge0\text{ and all }x\in\mathbb{R}^n,
\end{equation}
for some $\eta\ge0$. In particular, the perturbation vanishes at $a$, so $a$ remains an
equilibrium. The class includes $p(t,x)=A(t)(x-a)$ for every measurable matrix
function $A$ with $\|A(t)\|_{\mathrm{op}}\le\eta$ almost everywhere; no symmetry or
potential structure is imposed.

The classical theory of stability radii quantifies the distance from a nominal
system to instability under specified perturbations. In the linear setting,
Hinrichsen and Pritchard \cite{Hinrichsen1986} introduced real and complex stability radii;
robustness against time-varying linear and nonlinear perturbations has also been
studied in this framework \cite{Hinrichsen1992}. For example, if
$f(x)=\frac12\langle Qx,x\rangle$, with $Q=Q^\top\succ0$, the nominal system is
$\dot x=-Qx$. For arbitrary measurable matrix functions satisfying
$\|A(t)\|_{\mathrm{op}}\le\eta<\lambda_{\min}(Q)$, the elementary estimate
\[
 \frac12\frac{d}{dt}\|x\|^2
 \le -\bigl(\lambda_{\min}(Q)-\eta\bigr)\|x\|^2
\]
gives uniform exponential stability of $\dot x=-(Q+A(t))x$. On the other
hand, for $\eta>\lambda_{\min}(Q)$ one may choose a constant perturbation
$A=-\alpha I$ with $\lambda_{\min}(Q)<\alpha<\eta$ to obtain an unstable
system. Thus the smallest eigenvalue of $Q$ determines the robustness
radius in this setting. We seek an analogous exact formula for the nonlinear
and possibly nonsmooth dynamics \eqref{eq:intro-system}, without assuming
convexity or differentiability of $f$.

Robustness of gradient flows is also relevant to optimization in the presence
of inaccurate gradient evaluations. Cui, Jiang and Sontag \cite{Cui2024} study
perturbed smooth gradient flows using small-disturbance input-to-state stability,
which controls the limiting deviation from an optimum in terms of the size
of an external disturbance. Our question is different: we consider state-relative
disturbances \eqref{eq:intro-bound} that preserve the equilibrium, and determine
the largest admissible magnitude for which a uniform stability property holds.

For unperturbed gradient systems, the relationship between stability and local
minimality is classical. In the smooth setting, asymptotic stability is closely
related to local minimality and isolation as a critical point \cite{Hirsch1974,Khalil1996}.
For real analytic functions, Absil and Kurdyka \cite{Absil2006} characterized Lyapunov
stability in terms of local minimality, including nonstrict minima.
For nonsmooth subanalytic functions, Bolte, Daniilidis and Lewis \cite{Bolte2007}
established a subgradient {\L}ojasiewicz inequality and studied convergence of
subgradient trajectories. Bolte, Daniilidis, Ley and Mazet \cite{Bolte2010}
characterized {\L}ojasiewicz inequalities through properties of semiconvex
subgradient flows. Hauer and Maz\'on \cite[Theorem~3.28]{Hauer2019} related Lyapunov
stability and local minimality for metric gradient flows under suitable
Kurdyka--{\L}ojasiewicz--Simon assumptions. In discrete time, Josz and Lai
\cite{Josz2023-1} investigated Lyapunov stability of constant-step subgradient methods
for locally Lipschitz semialgebraic functions, while Bolte et al.\ \cite{Bolte2026}
studied inexact subgradient methods with persistent additive errors.

The geometric quantities central to our analysis are the lower quadratic
growth modulus and the nonsmooth slope, respectively,
\[
 \gamma_f(a):=\liminf_{\substack{x\to a\\ x\ne a}}
       \frac{2(f(x)-f(a))}{\|x-a\|^2},
 \qquad
 \mathfrak{m}_f(x):=\operatorname{dist}(0,\partial f(x)).
\]
Quadratic growth and subdifferential error bounds are intimately related. Drusvyatskiy and Ioffe \cite[Theorem~3.1]{Drusvyatskiy2015} established the equivalence between
quadratic growth and strong metric subregularity of the subdifferential
at local minimizers of subdifferentially continuous semialgebraic functions,
including a quantitative estimate in the direction from subregularity to
growth. Pham \cite{Pham2020} related growth orders, subgradient error bounds,
and {\L}ojasiewicz exponents to tangency varieties of semialgebraic functions. The {\L}ojasiewicz gradient exponent has also been studied in connection
with topological invariants of plane curve singularities \cite{Nguyen2019},
while {\L}ojasiewicz-type inequalities provide a tool for establishing
global error bounds for nonsmooth definable functions \cite{Hoang2016}.
Here we use the local subanalytic geometry and the chain rule for locally
semiconvex functions to identify exact asymptotic constants.
Here we use the local subanalytic geometry and the chain rule for locally
semiconvex functions to identify exact asymptotic constants. These constants
yield a common Lyapunov function for the full family of nonconservative
perturbations \eqref{eq:intro-bound}; quadratic growth alone is not merely
used as a sufficient condition.

Our main results are as follows.
\begin{itemize}
 \item For the unperturbed flow, Lyapunov stability and asymptotic stability
 are equivalent to local minimality and strict local minimality, respectively
 (Theorems~\ref{thm:stable} and \ref{thm:asymptotic}).
 We give local proofs that do not impose a global lower bound on $f$.

 \item If $\gamma_f(a)>0$, the exact slope moduli are
 \[
  \liminf_{\substack{x\to a\\x\ne a}}
    \frac{\mathfrak{m}_f(x)^2}{f(x)-f(a)}=2\gamma_f(a),
  \qquad
  \liminf_{\substack{x\to a\\x\ne a}}
     \frac{\mathfrak{m}_f(x)}{\|x-a\|}=\gamma_f(a)
 \]
 (Lemma~\ref{lem:exact-slope}). In particular, the exact strong metric
 subregularity modulus of $\partial f$ at $(a,0)$ is
 $1/\gamma_f(a)$ (Corollary~\ref{cor:subreg}).

 \item The uniform robust Lyapunov stability radius is
 \[
  \eta_{\mathrm{rob}}^*(a)=\max\{0,\gamma_f(a)\}
 \]
 (Theorem~\ref{thm:radius}). It is unchanged when the family of regular
 perturbations is restricted to symmetric constant matrices, arbitrary
 constant matrices, or measurable time-dependent matrices. The upper
 bound is established by considering negative scalar
 perturbations, whereas the lower bound applies to the entire nonlinear
 perturbation family.

 \item For every finite $0\le\eta<\gamma_f(a)$ and every rate
 $0<\lambda<\gamma_f(a)-\eta$, Theorem~\ref{thm:exponential} gives a uniform
 local exponential estimate
 \[
  \|x(t)-a\|\le K e^{-\lambda(t-t_0)}\|x_0-a\|
 \]
 and energy and finite-length estimates. It follows that the uniform
 Lyapunov, asymptotic and exponential stability radii coincide
 (Corollary~\ref{cor:all-radii}). The rate threshold is sharp as a
 guarantee over the class of functions under consideration.

 \item We characterize the radius using tangency multipliers of the
 limiting subdifferential (Theorem~\ref{thm:tangency}) and, in the
 semialgebraic setting, the tangency exponent and its leading coefficient
 (Corollary~\ref{cor:tangency-exp}). Examples show the possible behavior at
 the boundary radius, illustrate the nonsmooth, nonconvex setting,
 and show why subanalyticity matters (Example~\ref{ex:non-subanalytic}).
\end{itemize}
Local semiconvexity gives local existence and uniqueness, as well as continuation of bounded trajectories. No global lower bound on $f$ is assumed; even the unperturbed flow of $f(x)=-x^4$ can escape in finite time. We establish stability on the maximal interval of existence and use continuation once a trajectory is confined to a bounded neighborhood.

Section~\ref{sec:prelim} introduces the necessary local calculus, the
perturbation classes and well-posedness. Section~\ref{sec:unperturbed}
establishes the stability criteria for the unperturbed system.
Section~\ref{sec:robustness} proves the exact slope and robustness formulas.
Section~\ref{sec:exp-tangency} develops exponential estimates, the tangency
characterization and examples.

\section{Preliminaries and well-posedness}\label{sec:prelim}

\subsection{Local semiconvexity and subgradient calculus}

We use the Euclidean inner product $\langle \cdot,\cdot\rangle$ and norm
$\|\cdot\|$, and write $B(a,r)$ and $\overline B(a,r)$ for the
open and closed balls of radius $r$ centered at $a$. For a finite-valued
continuous function $f$, we use the limiting subdifferential $\partial f$
as in \cite{Rockafellar1998,Mordukhovich2006}. Recall that the Fr\'echet subdifferential is
\[
 \widehat\partial f(x)=
 \left\{v\in\mathbb{R}^n:\liminf_{\substack{y\to x\\y\ne x}}
 \frac{f(y)-f(x)-\langle v,y-x\rangle}{\|y-x\|}\ge0\right\},
\]
and the limiting subdifferential consists of all limits of sequences
$v_j\in\widehat\partial f(x_j)$ such that $x_j\to x$ and
$f(x_j)\to f(x)$. A point $a$ is critical if $0\in\partial f(a)$.
We set $\mathfrak{m}_f(x)=\operatorname{dist}(0,\partial f(x))$.

\begin{definition}\label{def:semiconvex}
A finite-valued function $f$ on an open set $U\subset\mathbb{R}^n$ is
\emph{locally semiconvex} if, for every $a\in U$, there exist an open
convex neighborhood $V\subset U$ of $a$ and a constant $M\ge0$
such that $x\mapsto f(x)+\frac{M}{2}\|x\|^2$ is convex on $V$.
\end{definition}

Local semiconvexity is weaker than the existence of a single quadratic
correction making $f$ convex on the whole space, as in the global
semiconvexity condition of \cite{Bolte2010}. It includes finite-valued
convex functions and finite-valued lower-$C^2$ functions.
Recall that a lower-$C^2$ function admits, locally, a representation
$f(x)=\max_{s\in S}F(x,s)$, where $S$ is compact and $F$ and its
first and second derivatives in $x$ are jointly continuous \cite{Rockafellar1998}.
On a sufficiently small closed ball contained in the representation
neighborhood, the Hessians $\nabla^2_xF(x,s)$ are uniformly bounded
below by $-MI$. Hence every $F(\cdot,s)+\frac{M}{2}\|\cdot\|^2$
is convex on the ball, and so is their pointwise maximum. This proves
local semiconvexity of $f$.

On an open convex neighborhood $V$ on which the quadratic correction
is convex, the smooth sum rule and convex subgradient inequality give
\begin{equation}\label{eq:semiconvex}
 f(y)\ge f(x)+\langle v,y-x\rangle-\frac M2\|y-x\|^2,
 \qquad x,y\in V,\quad v\in\partial f(x).
\end{equation}
Conversely, if this inequality holds for a vector $v$ and all $y\in V$,
then $v\in\widehat\partial f(x)\subset\partial f(x)$.
Local convexification also implies that $f$ is locally Lipschitz and
that $\partial f$ has nonempty, compact, convex values, is locally
bounded and has a closed graph. In particular, the infimum defining
$\mathfrak{m}_f(x)$ is attained. Adding \eqref{eq:semiconvex} for two points yields
the hypomonotonicity estimate
\begin{equation}\label{eq:hypo}
 \langle v-w,x-y\rangle\ge-M\|x-y\|^2,\qquad
 x,y\in V,\quad v\in\partial f(x),\quad w\in\partial f(y).
\end{equation}

If $x:I\to\mathbb{R}^n$ is locally absolutely continuous, then so is $f\circ x$.
At a time at which both functions are differentiable, apply
\eqref{eq:semiconvex} with comparison point $x(t+h)$, using
successively $h>0$ and $h<0$. Letting $h\to0$ gives the chain rule
\begin{equation}\label{eq:chain}
 \frac{d}{dt} f(x(t))=\langle v,\dot x(t)\rangle
 \quad\text{for every }v\in\partial f(x(t)),\quad\text{a.e.\ }t\in I .
\end{equation}
The exceptional set of times can be chosen independently of $v$.

\subsection{Subanalyticity and the {\L}ojasiewicz inequality}

We use subanalytic sets and functions in the usual sense (see, e.g. \cite{Bierstone1988,Dries1996}). 

\begin{definition}
A subset \(A\) of \(\mathbb{R}^{n}\) is called semianalytic if each point of \(\mathbb{R}^{n}\) admits a neighborhood \(V\) for which \(A \cap V\) assumes the following form:
\[\bigcup_{i = 1}^{p}\bigcap_{j = 1}^{q_i}\{x\in V:f_{ij}(x) > 0,g_{ij}(x) = 0\},\]
where the functions \(f_{ij},g_{ij}:V \to \mathbb{R}\) are real analytic for all \(i =1, \dots, p, j=1,\dots, q_i\).
\end{definition}
\begin{definition}
\begin{itemize}
    \item[(i)] The set \(A\) is called subanalytic if each point of \(\mathbb{R}^{n}\) admits a neighborhood \(V\) such that
\[A\cap V = \{x\in \mathbb{R}^{n}:\exists\,y\in\mathbb R^m,\ (x,y)\in B\},\]
where \(B\) is a bounded semianalytic subset of \(\mathbb{R}^{n}\times \mathbb{R}^{m}\) for some \(m\geq 1\) (i.e. there is a bounded semianalytic subset of \(\mathbb{R}^{n}\times \mathbb{R}^{m}\) such that $A \cap V = \pi(B)$, where $\pi \colon \mathbb{R}^{n}\times \mathbb{R}^{m} \to \mathbb{R}^n$ is the projection).
\item[(ii)] Given \(m,n\in \mathbb{N}^{*}\), a function \(f:\mathbb{R}^{n}\to \mathbb{R} \cup \{+\infty\}\) (respectively, a point-to-set operator \(T:\mathbb{R}^{n}\rightrightarrows \mathbb{R}^{m}\)) is called subanalytic if its graph is a subanalytic subset of \(\mathbb{R}^{n}\times \mathbb{R}\) (respectively, of \(\mathbb{R}^{n}\times \mathbb{R}^{m}\)).
\end{itemize}
\end{definition}
Now, we present a notion which is the so-called global subanalyticity.
\begin{definition}
\begin{itemize}
    \item[(i)] A subset \(S\) of \(\mathbb{R}^{n}\) is called globally subanalytic if its image under the mapping $c_n \colon S \subseteq \mathbb{R}^n \to (-1,1)^n$, given by \[c_{n}(x_{1},\ldots ,x_{n}) = \left(\frac{x_{1}}{\sqrt{1 + x_{1}^{2}}},\ldots ,\frac{x_{n}}{\sqrt{1 + x_{n}^{2}}}\right),\] is a subanalytic subset of \(\mathbb{R}^{n}\).
    \item[(ii)] An extended-real-valued function (respectively, a multivalued mapping) is called globally subanalytic if its graph is globally subanalytic. 
\end{itemize}
\end{definition}
We use the following properties of subanalytic sets (\cite{Bierstone1988,Dries1996}).
\begin{itemize}
    \item Globally subanalytic sets are subanalytic, and conversely any bounded subanalytic set is globally subanalytic. 
    \item Subanalytic sets are closed under locally finite union and intersection.
    \item The complement of a subanalytic set is subanalytic (Gabrielov's theorem).
    \item If \(A\) is subanalytic, then so are its closure \(\overline{A}\), its interior \(\operatorname {int} A\), and its boundary \(\operatorname{bd}A\).
    \item Curve selection lemma (see, e.g., \cite{Bierstone1988}): If \(A\) is a subanalytic subset of \(\mathbb{R}^{n}\) and \(a\in \operatorname{bd}A\), then there exists an analytic path \(z:(- 1,1)\to \mathbb{R}^{n}\) satisfying \(z(0) = a\) and \(z((0,1))\subset A\).
    \item Path connectedness (see, e.g., \cite{Dries1996}): Any subanalytic set has a locally finite number of connected components. Each component is subanalytic and subanalytically path connected; that is, every two points can be joined by a continuous subanalytic path that lies entirely in the set.
    
\end{itemize}

The following subgradient version of the {\L}ojasiewicz inequality
will be used repeatedly.

\begin{theorem}[{\cite[Theorem~3.1]{Bolte2007}}]\label{thm:KL}
Let $f:\mathbb{R}^n\to\mathbb{R}\cup\{+\infty\}$ be subanalytic, with closed
domain and $f|_{\operatorname{dom}f}$ continuous. If
$0\in\partial f(a)$, there are a neighborhood $U$ of $a$,
$C>0$ and $\theta\in[0,1)$ such that
\begin{equation}\label{eq:KL}
 \mathfrak{m}_f(x)\ge C|f(x)-f(a)|^\theta,\qquad
 x\in U\cap\operatorname{dom}f,\quad f(x)\ne f(a).
\end{equation}
\end{theorem}

In particular, all critical points sufficiently close to $a$ have
the same value as $a$. The inequality applies to the finite-valued
locally semiconvex subanalytic functions considered here.

\subsection{Perturbations and stability notions}

For $t_0\ge0$, a trajectory of
\begin{equation}\label{eq:system}
 0\in\dot x(t)+\partial f(x(t))+p(t,x(t)),\qquad x(t_0)=x_0
\end{equation}
is a locally absolutely continuous curve
$x:[t_0,T)\to\mathbb{R}^n$ satisfying the inclusion almost everywhere.
A trajectory is maximal if it has no extension to a larger
interval of this form. The unperturbed system is obtained by
taking $p\equiv0$.

\begin{definition}\label{def:regular}
Fix a point $a$ and $\eta\ge0$. A map
$p:[0,\infty)\times\mathbb{R}^n\to\mathbb{R}^n$ is a \emph{regular perturbation}
of size at most $\eta$ relative to $a$ if:
\begin{enumerate}
 \item[(R1)] $t\mapsto p(t,x)$ is Lebesgue measurable for every $x$.
 \item[(R2)] For each compact $K\subset\mathbb{R}^n$, there is $L_K<\infty$
 (possibly depending on $p$) such that, for almost every $t$ and
 every $x,y\in K$,
 \[
     \|p(t,x)-p(t,y)\|\le L_K\|x-y\|.
 \]
 \item[(R3)] For almost every $t$ and every $x\in\mathbb{R}^n$,
 \begin{equation}\label{eq:p-bound}
     \|p(t,x)\|\le\eta\|x-a\|.
 \end{equation}
\end{enumerate}
We denote this family by $\mathcal{P}_{\le\eta}$ and, for $\eta>0$, set
$\mathcal{P}_{<\eta}:=\bigcup_{0\le\rho<\eta}\mathcal{P}_{\le\rho}$.
\end{definition}

The null sets of exceptional times in (R2) and (R3) are independent of
the spatial variables on each compact set, so a countable exhaustion
gives a common null set. Every $p\in\mathcal{P}_{\le\eta}$ satisfies
$p(t,a)=0$ almost everywhere; hence a critical point $a$ of $f$
is an equilibrium of \eqref{eq:system}. The class includes
$p(t,x)=A(t)(x-a)$ for measurable real matrices $A(t)$ with
$\|A(t)\|_{\mathrm{op}}\le\eta$ almost everywhere.

\begin{definition}\label{def:stability}
Let $a$ be an equilibrium of the unperturbed system. It is \emph{Lyapunov stable} if, for each $\varepsilon>0$, there
is $\delta>0$ such that every maximal trajectory with
$x(0)\in B(a,\delta)$ is global and satisfies
$\|x(t)-a\|<\varepsilon$ for all $t\ge0$.
It is \emph{asymptotically stable} if it is Lyapunov stable and
there is $r>0$ such that all maximal trajectories with
$x(0)\in B(a,r)$ are global and converge to $a$.
\end{definition}

\begin{definition}[Uniform robustness]\label{def:robust}
Let $a$ be an equilibrium of the perturbed system \eqref{eq:intro-system}, let $0\in\partial f(a)$ and let $\mathcal{P}$ be a family of regular perturbations relative to $a$.
\begin{enumerate}
 \item[(i)] The equilibrium $a$ is \emph{uniformly Lyapunov stable}
 with respect to $\mathcal{P}$ if for every $\varepsilon>0$ there is
 $\delta>0$ such that, for each $p\in\mathcal{P}$, $t_0\ge0$, and
 $x_0\in B(a,\delta)$, the maximal trajectory of \eqref{eq:system}
 is global and satisfies $\|x(t)-a\|<\varepsilon$ for all
 $t\ge t_0$.
 \item[(ii)] It is \emph{uniformly robustly Lyapunov stable} if
 (i) holds for $\mathcal{P}_{<\eta}$ for some $\eta>0$. Its uniform
 Lyapunov stability radius is
 \[
  \eta_{\mathrm{rob}}^*(a):=
  \sup\bigl(\{0\}\cup\{\eta>0:a\text{ is uniformly Lyapunov stable
  w.r.t.\ }\mathcal{P}_{<\eta}\}\bigr).
 \]
 \item[(iii)] It is \emph{uniformly locally asymptotically stable}
 with respect to $\mathcal{P}$ if (i) holds and there is $\delta_0>0$
 such that, for each $\varepsilon>0$, there is $T>0$ for which
 all trajectories with $p\in\mathcal{P}$, $t_0\ge0$ and
 $x_0\in B(a,\delta_0)$ are global and satisfy
 $\|x(t)-a\|<\varepsilon$ for every $t\ge t_0+T$.
 Let $S_{\mathrm{as}}(f,a)$ be the set of $\eta\ge0$ such that
 $a$ is uniformly locally asymptotically stable with respect to
 $\mathcal{P}_{\le\eta}$. Its uniform local asymptotic stability radius is
 \[
  r_{\mathrm{rob}}(f,a):=\sup\bigl(\{0\}\cup S_{\mathrm{as}}(f,a)\bigr).
 \]
 \item[(iv)] It is \emph{uniformly locally exponentially stable}
 with respect to $\mathcal{P}$ if there are $r,K,\lambda>0$ such
 that all trajectories with $p\in\mathcal{P}$, $t_0\ge0$ and
 $x_0\in B(a,r)$ are global and satisfy
 \[
    \|x(t)-a\|\le K e^{-\lambda(t-t_0)}\|x_0-a\|,
    \qquad t\ge t_0.
 \]
 Define the exponential stability radius $r_{\exp}(f,a)$ by the
 same supremum as in (iii), with uniform local exponential
 stability in place of uniform local asymptotic stability.
\end{enumerate}
\end{definition}

All uniformity statements are with respect to the initial time and
the entire perturbation family; in particular, the constants are
not allowed to depend on the individual $L_K$ in (R2).
The radii take values in $[0,+\infty]$. Since uniform local
exponential stability implies uniform local asymptotic stability,
which in turn implies uniform Lyapunov stability, and
$\mathcal{P}_{<\eta}\subseteq\mathcal{P}_{\le\eta}$ for $\eta>0$, we have
\begin{equation}\label{eq:inequality-radii}
 0\le r_{\exp}(f,a)\le r_{\mathrm{rob}}(f,a)\le\eta_{\mathrm{rob}}^*(a).
\end{equation}

\subsection{Existence, uniqueness and continuation}

The next proposition concerns only local semiconvexity, without
a subanalyticity assumption.

\begin{proposition}\label{prop:wellposed}
Let $f:\mathbb{R}^n\to\mathbb{R}$ be locally semiconvex. For every finite
$\eta\ge0$, $p\in\mathcal{P}_{\le\eta}$, $t_0\ge0$ and $x_0\in\mathbb{R}^n$,
system \eqref{eq:system} admits a unique maximal trajectory
$x\in\mathrm{AC}_{\mathrm{loc}}([t_0,T_{\max});\mathbb{R}^n)$. If this trajectory is bounded
on its maximal interval, then $T_{\max}=+\infty$.
\end{proposition}

\begin{proof}
\emph{Local existence.}
Fix $t_0$ and $x_0$. Choose $R>0$ such that
$\overline B(x_0,2R)$ lies in an open convex neighborhood $V$
on which \eqref{eq:semiconvex} holds. Let $K$ bound the norms of
all subgradients on this ball and let $H$ bound $\|p(t,x)\|$
there for almost every $t$; such bounds follow from local
boundedness of $\partial f$ and \eqref{eq:p-bound}. Choose $T>0$
with $(K+H)T<R$.

For $N\ge1$, set $h=T/N$, $t_j=t_0+jh$, and construct
$x_N$ recursively by setting $x_N(t_0)=x_0$, $y_j=x_N(t_j)$,
choosing $v_j\in\partial f(y_j)$, and defining
\[
 x_N(t)=y_j-(t-t_j)v_j-\int_{t_j}^t p(s,y_j)\,ds,\qquad
 t_j\le t\le t_{j+1},\quad 0\le j<N.
\]
By induction, $\|x_N(t)-x_0\|\le(K+H)(t-t_0)<R$ and
$\|\dot x_N\|\le K+H$ almost everywhere. In particular,
the curves are equi-Lipschitz and uniformly bounded on
$[t_0,t_0+T]$. Define step functions $y_N(t)=y_j$ and
$v_N(t)=v_j$ for $t_j\le t<t_{j+1}$. By Arzel\`a--Ascoli
and weak-* sequential compactness of bounded subsets of
$L^\infty$ on this finite interval (its predual $L^1$ is
separable), along a subsequence $x_N\to x$ uniformly and
$v_N\rightharpoonup^* v$ in $L^\infty$. Since
$\|x_N-y_N\|_{L^\infty}\le(K+H)h$, we also have $y_N\to x$
uniformly. The measurability and uniform local Lipschitz bounds
on $p$ give
$p(\cdot,y_N(\cdot))\to p(\cdot,x(\cdot))$ in $L^1$.
Passing to the limit in the integral formula for $x_N$ yields
\[
 x(t)=x_0-\int_{t_0}^t\bigl(v(s)+p(s,x(s))\bigr)\,ds.
\]

We verify that $v(t)\in\partial f(x(t))$ almost everywhere.
For every fixed $z\in V$, \eqref{eq:semiconvex} gives
\[
 f(z)\ge f(y_N(t))+\langle v_N(t),z-y_N(t)\rangle
                       -\frac M2\|z-y_N(t)\|^2
 \qquad\text{a.e.\ }t.
\]
Multiply by a nonnegative bounded measurable time test function
and integrate. Uniform convergence of $y_N$ and weak-* convergence
of $v_N$ allow passage to the limit. Since the test function is
arbitrary, the same inequality with $x(t),v(t)$ holds almost
everywhere for the fixed $z$. Taking a countable dense subset
of $V$ and then using continuity in $z$ gives the inequality
for all $z\in V$ outside a single null set. The converse of
\eqref{eq:semiconvex} proves the inclusion.

\smallskip\noindent
\emph{Uniqueness.}
Suppose that $x$ and $y$ are two solutions from the same initial
condition. Work first on a short common interval contained in
a semiconvexity neighborhood. Write
$\dot x=-v-p(t,x)$, $\dot y=-w-p(t,y)$ with
$v\in\partial f(x)$ and $w\in\partial f(y)$ almost everywhere.
By \eqref{eq:hypo} and (R2), for a suitable constant $L$,
\[
 \frac12\frac{d}{dt}\|x-y\|^2\le(M+L)\|x-y\|^2
 \quad\text{a.e.}
\]
Gr\"onwall's inequality gives local uniqueness. Repeating this
argument at common points of the two trajectories proves uniqueness
on their common interval of existence. Local solutions can thus
be joined to give a unique maximal trajectory.

\smallskip\noindent
\emph{Continuation.}
Suppose that $T_{\max}<+\infty$ and that $x$ is bounded. Its
range lies in a compact ball $D$. Local boundedness of
$\partial f$ and \eqref{eq:p-bound} give
\[
 \|\dot x(t)\|\le
 \sup_{\substack{y\in D\\v\in\partial f(y)}}\|v\|
   +\eta\max_{y\in D}\|y-a\|<+\infty
 \quad\text{a.e.\ }t\in[t_0,T_{\max}).
\]
Consequently, $x$ is Lipschitz on this interval and has a limit
$x_*$ as $t\uparrow T_{\max}$. Extending to $x(T_{\max})=x_*$ and
concatenating with a local solution from $(T_{\max},x_*)$
contradicts maximality.
\end{proof}

\section{Stability of the unperturbed subgradient system}\label{sec:unperturbed}

We first record the convergence property needed in the stability
criteria. Consider
\begin{equation}\label{eq:unperturbed}
 0\in\dot x(t)+\partial f(x(t)),\qquad x(0)=x_0 .
\end{equation}
By Proposition~\ref{prop:wellposed} with $p=0$, there is a unique
maximal trajectory. The chain rule \eqref{eq:chain} with
$v=-\dot x(t)$ gives
\[
 -(f\circ x)'(t)=\|\dot x(t)\|^2.
\]
For any other $w\in\partial f(x(t))$ the same chain rule implies
$\|\dot x(t)\|^2=-\langle w,\dot x(t)\rangle
 \le\|w\|\|\dot x(t)\|$. Since $-\dot x(t)$ is itself a
subgradient, $\|\dot x(t)\|=\mathfrak{m}_f(x(t))$ almost everywhere.
Thus
\begin{equation}\label{eq:dissipation}
 -(f\circ x)'(t)=\|\dot x(t)\|^2=\mathfrak{m}_f(x(t))^2
 \qquad\text{a.e.}
\end{equation}

\begin{proposition}\label{prop:conv}
Let $f:\mathbb{R}^n\to\mathbb{R}$ be locally semiconvex and subanalytic.
Every bounded maximal trajectory of \eqref{eq:unperturbed}
is global, has finite length and converges to a critical point of $f$.
\end{proposition}

\begin{proof}
We give a localization of the finite-length argument in
\cite[Theorem~4.5]{Bolte2007}. By Proposition~\ref{prop:wellposed},
a bounded maximal trajectory $x$ is global. The closure of its
range is compact, so $h(t):=f(x(t))$ decreases by
\eqref{eq:dissipation} to a finite limit $\ell$, and
$\int_0^\infty\|\dot x(t)\|^2\,dt<+\infty$.
Choose $t_j\to\infty$ at which the inclusion holds and
$\dot x(t_j)\to0$. Along a subsequence $x(t_j)\to b$; by
closedness of $\operatorname{gph}\partial f$ and continuity of $f$,
$0\in\partial f(b)$ and $f(b)=\ell$.

If $h$ reaches $\ell$, \eqref{eq:dissipation} makes $x$ constant
thereafter. Otherwise take $r,C>0$ and $\theta\in[0,1)$
as in Theorem~\ref{thm:KL} at $b$. While $x(t)\in B(b,r)$,
\eqref{eq:dissipation} and \eqref{eq:KL} imply
\[
 -\frac{d}{dt}(h(t)-\ell)^{1-\theta}
 \ge C(1-\theta)\|\dot x(t)\|
 \quad\text{a.e.}
\]
Choose $j$ so large that $\|x(t_j)-b\|<r/2$ and
$(h(t_j)-\ell)^{1-\theta}<C(1-\theta)r/2$.
Integrating up to a hypothetical first exit from $B(b,r)$
gives length less than $r/2$, a contradiction. Thus $x$ stays
in this ball for $t\ge t_j$. Integrating to infinity gives
finite length on $[t_j,+\infty)$ and hence on $[0,+\infty)$.
The trajectory converges, and the subsequence identifies its
limit as $b$.
\end{proof}

\begin{theorem}[Lyapunov stability and local minimality]\label{thm:stable}
Let $f:\mathbb{R}^n\to\mathbb{R}$ be locally semiconvex and subanalytic.
Then $a$ is a Lyapunov stable equilibrium of
\eqref{eq:unperturbed} if and only if $a$ is a local minimizer of $f$.
\end{theorem}

\begin{proof}
By translation, assume that $a=0$ and $f(0)=0$. Suppose first that $0$ is a local minimizer. Using the Fermat Rule, we have $0\in\partial f(0)$. Choose a neighborhood $U$ of $0$ on which $f\ge0$ and constants $C>0$, $\theta\in[0,1)$ such that
\[
 \mathfrak{m}_f(x)\ge C f(x)^\theta\qquad(x\in U,\ f(x)>0).
\]
It suffices to consider $\varepsilon>0$ with $\overline B(0,\varepsilon)\subset U$. By continuity, choose $0<\delta<\varepsilon/2$ such that
\[
 \frac{f(x_0)^{1-\theta}}{C(1-\theta)}<\frac\varepsilon2
 \qquad(x_0\in B(0,\delta)).
\]
Let $x:[0,T_{\max})\to\mathbb R^n$ be the maximal trajectory
starting at $x_0\in B(0,\delta)$, given by Proposition~\ref{prop:wellposed} with $p=0$. Suppose it first leaves $B(0,\varepsilon)$ at some $T<T_{\max}$.
On $[0,T]$, put $h=f\circ x$. The chain rule, applied locally on compact time intervals, gives $h'=-\|\dot x\|^2$ and $\|\dot x\|=\mathfrak{m}_f(x)$ almost everywhere. Wherever $h>0$,
\[
 -\frac{d}{dt}h^{1-\theta}
 =(1-\theta)h^{-\theta}\|\dot x\|^2
 \ge C(1-\theta)\|\dot x\|.
\]
Integrating on intervals on which $h>0$ and passing to their endpoints yields the corresponding length bound. If $h$ reaches zero at a time $\tau\le T$, its nonnegativity and the energy identity imply $h=0$ and $\dot x=0$ almost everywhere on $[\tau,T]$. This also covers $h(0)=0$. Consequently,
\[
 \int_0^T\|\dot x(t)\|\,dt
 \le\frac{h(0)^{1-\theta}}{C(1-\theta)}<\frac\varepsilon2.
\]
But $\|x(T)-x_0\|\ge\varepsilon-\|x_0\|>\varepsilon/2$, a contradiction. Therefore $x(t)\in B(0,\varepsilon)$ throughout $[0,T_{\max})$. By Proposition~\ref{prop:wellposed}, $T_{\max}=+\infty$. Thus $0$ is Lyapunov stable.

Conversely, suppose that $0$ is a Lyapunov stable equilibrium of~\eqref{eq:unperturbed}. By Theorem~\ref{thm:KL}, there exist a neighborhood $U_0$ of $0$, a constant $C>0$, and an exponent $\theta\in[0,1)$ such that
\begin{align}\label{eq11}
{\mathfrak m}_f(x)\ge C|f(x)|^\theta,\qquad x\in U_0,\quad f(x)\ne0.
\end{align}
Choose $\varepsilon>0$ such that $\overline B(0,\varepsilon)\subset U_0$. By stability, there exists $0<\delta<\varepsilon/2$ such that every maximal trajectory starting in $B(0,\delta)$ satisfies $$x(t)\in B(0,\varepsilon/2) \qquad\text{for all }t\ge0.$$
Fix $x_0\in B(0,\delta)$ and let $x$ be the corresponding maximal trajectory. By Theorem~\ref{finite-length}, there exists $b\in\overline B(0,\varepsilon/2)\subset U_0$ such that
$$x(t)\to b, \qquad 0\in\partial f(b).$$
If $f(b)\ne0$, the preceding slope inequality would give $\mathfrak{m}_f(b)>0$, contradicting criticality. Hence $f(b)=0$. By continuity of $f$ and monotonicity of the energy, $$f(x_0)\ge f(x(t))\longrightarrow f(b)=0.$$
Thus $f(x_0)\ge0$ for every $x_0\in B(0,\delta)$, and $0$ is a local minimizer of $f$.
\end{proof}

\begin{theorem}[Asymptotic stability and strict local minimality]\label{thm:asymptotic}
Let $f:\mathbb{R}^n\to\mathbb{R}$ be locally semiconvex and subanalytic.
Then $a$ is an asymptotically stable equilibrium of
\eqref{eq:unperturbed} if and only if $a$ is a strict local
minimizer of $f$.
\end{theorem}

\begin{proof}
By translation take $a=0$ and $f(0)=0$, and write $B_s=B(0,s)$. Suppose that $0$ is a strict local minimum of $f$. Then there exists $\epsilon_1>0$ such that
    \begin{align*}
        f(x) > f(0),\ \forall x \in B_{\epsilon_1}\setminus \{0\},
    \end{align*}
    and $0$ is a critical point of $f$. On the other hand, there exist $\epsilon_2, C > 0$ and $\theta \in [0, 1)$ such that the \L ojasiewicz inequality satisfies
    \begin{equation}\label{eq12}
    {
\mathfrak{m}_f(x) \geq C|f(x)|^\theta,\qquad x\in B_{\epsilon_2},\ f(x)\ne0.
}
\end{equation}
By Theorem~\ref{thm:stable}, $0$ is Lyapunov stable. Put
$\epsilon'=\min\{\epsilon_1,\epsilon_2\}$. By Definition~\ref{def:stability}, there exists $\delta>0$ such that every maximal trajectory starting in $B_\delta$
is global and remains in $B_{\epsilon'/2}$. Proposition~\ref{prop:conv} gives a critical point $b\in\overline B(0,\epsilon'/2)\subset B_{\epsilon'}$
such that $x(t)\to b$. By \eqref{eq12}, $f(b)=0$. Strict local minimality then gives $b=0$, proving asymptotic stability.

Conversely, suppose that $0$ is asymptotically stable. Choose $\delta>0$ such that every trajectory starting in $B_\delta$ converges to $0$. By Theorem~\ref{thm:stable}, there is $r>0$ such that $f\ge f(0)$ on $B_r$. If $0$ were not a strict local minimizer, there would be $b\ne0$ with $b\in B_{\min\{r,\delta\}}$ and $f(b)=f(0)$. Such a point is a local minimizer, so $0\in\partial f(b)$. The constant trajectory $x(t)=b$ contradicts attraction to $0$.
\end{proof}

\section{Exact slope moduli and the robustness radius}\label{sec:robustness}

Put
\begin{equation}\label{eq:gamma}
 F(x):=f(x)-f(a),\qquad
 \gamma_f(a):=\liminf_{\substack{x\to a\\x\ne a}}
                 \frac{2F(x)}{\|x-a\|^2}.
\end{equation}
At a critical point, \eqref{eq:semiconvex} gives
$F(x)\ge-\frac M2\|x-a\|^2$ near $a$, so
$\gamma_f(a)\in(-\infty,+\infty]$. If $\gamma_f(a)>0$,
then $a$ is necessarily a strict local minimizer. The
following identities are the quantitative ingredients of
the robustness theorem.

\subsection{Exact slope moduli}

\begin{lemma}[Exact slope moduli]\label{lem:exact-slope}
Let $f:\mathbb{R}^n\to\mathbb{R}$ be locally semiconvex and subanalytic and
suppose that $\gamma_f(a)>0$. Then
\begin{equation}\label{eq:exact-kl}
 \liminf_{\substack{x\to a\\x\ne a}}
     \frac{\mathfrak{m}_f(x)^2}{F(x)}=2\gamma_f(a)
\end{equation}
and
\begin{equation}\label{eq:exact-sr}
 \liminf_{\substack{x\to a\\x\ne a}}
     \frac{\mathfrak{m}_f(x)}{\|x-a\|}=\gamma_f(a).
\end{equation}
Both equalities are understood in $(0,+\infty]$. In particular,
for every finite $\kappa>0$ satisfying $\kappa^2<2\gamma_f(a)$
there is $r>0$ such that
\begin{equation}\label{eq:kl-half}
 \mathfrak{m}_f(x)\ge\kappa\sqrt{F(x)}\qquad (x\in B(a,r)).
\end{equation}
\end{lemma}

\begin{proof}
Let $\gamma=\gamma_f(a)$. For every finite $0<b<\gamma$,
there is $r>0$ such that
\begin{equation}\label{eq:qg}
 F(x)\ge\frac b2\|x-a\|^2,\qquad x\in B(a,r).
\end{equation}
In particular, $F(x)>0$ on $B(a,r)\setminus\{a\}$ and
$0\in\partial f(a)$.

\smallskip\noindent
\emph{Lower bound in \eqref{eq:exact-kl}.}
Set
\[
 \ell:=\liminf_{\substack{x\to a\\x\ne a}}
        \frac{\mathfrak{m}_f(x)}{\sqrt{F(x)}}.
\]
If $\ell=+\infty$, the required lower bound is immediate.
Suppose that $\ell<+\infty$. Choose $x_j\to a$, $x_j\ne a$,
and $v_j\in\partial f(x_j)$ such that
$\|v_j\|=\mathfrak{m}_f(x_j)$ and
$\|v_j\|/\sqrt{F(x_j)}\to\ell$. The vectors $v_j$ tend
to zero by continuity of $F$. The subanalytic set
\[
 \left\{(x,v,q):
  0<\|x-a\|<r,\ v\in\partial f(x),\
  q\ge0,\ q^2F(x)=\|v\|^2\right\}
\]
therefore has $(a,0,\ell)$ in its closure. By analytic curve
selection, there is an analytic arc $(z(s),w(s),q(s))$
starting at $(a,0,\ell)$ for $s=0$ and contained in the set
for all sufficiently small $s>0$.

Since $z(s)\ne a$ for $s>0$, we can write
\[
 z(s)-a=s^ku+O(s^{k+1}),\qquad u\ne0,\quad k\ge1.
\]
Subanalyticity of $F\circ z$ and positivity for $s>0$ give
a convergent Puiseux expansion with leading term
\[
 F(z(s))=ds^\alpha(1+o(1)),\qquad d>0,\quad\alpha>0.
\]
The growth estimate \eqref{eq:qg} implies $\alpha\le2k$.
Differentiating these expansions and applying the subgradient
chain rule \eqref{eq:chain} yields
\[
 (F\circ z)'(s)=\langle w(s),z'(s)\rangle
 \qquad\text{for a.e.\ sufficiently small }s>0.
\]
Consequently, for such $s$,
\begin{align*}
 q(s)=\frac{\|w(s)\|}{\sqrt{F(z(s))}}
 &\ge \frac{|(F\circ z)'(s)|}
              {\|z'(s)\|\sqrt{F(z(s))}}\\
 &=\frac{\alpha\sqrt d}{k\|u\|}
             s^{\alpha/2-k}(1+o(1)).
\end{align*}
If $\alpha<2k$, the right-hand side tends to $+\infty$,
contrary to $q(s)\to\ell<+\infty$. Hence $\alpha=2k$.
The definition of $\gamma$ now gives
\[
 \gamma\le\lim_{s\downarrow0}
       \frac{2F(z(s))}{\|z(s)-a\|^2}
       =\frac{2d}{\|u\|^2}.
\]
The existence of finite $\ell$ thus entails $\gamma<+\infty$.
Taking the limit in the estimate for $q(s)$ gives
\[
 \ell\ge \frac{2\sqrt d}{\|u\|}\ge\sqrt{2\gamma}.
\]
The lower bound follows, including the case $\gamma=+\infty$.

\smallskip\noindent
\emph{Upper bound in \eqref{eq:exact-kl}.}
It remains to consider $0<\gamma<+\infty$.
For sufficiently small $t>0$ set
\begin{equation}\label{eq:h}
 h(t):=\min_{\|x-a\|=t}F(x).
\end{equation}
The minimum exists by compactness. By local subanalyticity
and definable minimization, $h$ is subanalytic near $0$;
it is positive for small $t>0$ and tends to zero.
Furthermore,
$\liminf_{t\downarrow0}2h(t)/t^2=\gamma$. The one-variable
monotonicity theorem and the Puiseux expansion of $h$ give,
after shrinking the interval if needed,
\[
 h(t)=\frac{\gamma}{2}t^2+o(t^2),\qquad
 h'(t)=\gamma t+o(t).
\]
Choose $x_t$ on the sphere of radius $t$ with $F(x_t)=h(t)$.
The function $x\mapsto F(x)-h(\|x-a\|)$ is nonnegative
near $x_t$ and vanishes there. By Fermat's rule and the
smooth sum rule, since $h(\|\cdot-a\|)$ is $C^1$ near $x_t$,
\begin{equation}\label{eq:sphere-subgrad}
     h'(t)\frac{x_t-a}{t}\in\partial f(x_t).
\end{equation}
Consequently,
\[
 \frac{\mathfrak{m}_f(x_t)}{\sqrt{F(x_t)}}\le
      \frac{|h'(t)|}{\sqrt{h(t)}}\longrightarrow\sqrt{2\gamma}
      \quad(t\downarrow0).
\]
Together with the lower bound, this proves \eqref{eq:exact-kl}.
Inequality \eqref{eq:kl-half} follows from the definition of the
lower limit and $F(a)=\mathfrak{m}_f(a)=0$.

\smallskip\noindent
\emph{Proof of \eqref{eq:exact-sr}.}
For $x\ne a$ sufficiently close to $a$, write
\[
 \frac{\mathfrak{m}_f(x)}{\|x-a\|}
   =\frac{\mathfrak{m}_f(x)}{\sqrt{F(x)}}\,
        \frac{\sqrt{F(x)}}{\|x-a\|}.
\]
Equations \eqref{eq:exact-kl} and \eqref{eq:gamma} give the
lower limit at least $\gamma$, including $+\infty$.
For finite $\gamma$, \eqref{eq:sphere-subgrad} implies
$\mathfrak{m}_f(x_t)/t\le |h'(t)|/t\to\gamma$, which proves the reverse
bound.
\end{proof}

\begin{corollary}[Exact strong metric subregularity modulus]\label{cor:subreg}
Under the assumptions of Lemma~\ref{lem:exact-slope},
$\partial f$ is strongly metrically subregular at $(a,0)$ and
\begin{equation}\label{eq:subreg}
 \operatorname{subreg}(\partial f;a\mid 0)=\frac{1}{\gamma_f(a)},
\end{equation}
with the convention $1/(+\infty)=0$.
\end{corollary}

\begin{proof}
The exact modulus is the infimum of all $\kappa>0$ for which
there is $r>0$ such that
$\|x-a\|\le\kappa\,\operatorname{dist}(0,\partial f(x))$ for
$x\in B(a,r)$. By \eqref{eq:exact-sr}, the lower limit of
$\mathfrak{m}_f(x)/\|x-a\|$ is $\gamma_f(a)>0$. For each finite
$0<c<\gamma_f(a)$ this yields the desired inequality with
$\kappa=1/c$ on a sufficiently small ball. If $\gamma_f(a)$
is finite, any admissible $\kappa$ satisfies
$\mathfrak{m}_f(x)/\|x-a\|\ge 1/\kappa$ on the punctured ball, so
$\kappa\ge1/\gamma_f(a)$. Taking $c\uparrow\gamma_f(a)$
establishes the equality. If $\gamma_f(a)=+\infty$,
$c$ may be arbitrarily large and the infimum is zero.
\end{proof}

\begin{remark}\label{rem:exact}
The identities \eqref{eq:exact-kl}--\eqref{eq:exact-sr}
are quantitative statements. In particular, within our function
class, \eqref{eq:exact-sr} identifies the exact local
subdifferential error-bound constant in
\eqref{eq:subreg}, rather than merely its existence.
See \cite[Theorem~3.1]{Drusvyatskiy2015} for the relation between strong
metric subregularity and quadratic growth for semialgebraic
functions, and \cite[Theorem~4.2]{Pham2020} for related qualitative
results concerning growth, subregularity and {\L}ojasiewicz
exponents at isolated local minimizers.
The exponent $1/2$ in \eqref{eq:kl-half} is admissible but need
not be optimal: for instance, $f(x)=|x|$ at $a=0$ has
optimal exponent zero and $\gamma_f(0)=+\infty$.
\end{remark}

\subsection{Exact robust Lyapunov stability radius}

\begin{theorem}[Robust Lyapunov stability]\label{thm:radius}
Let $f:\mathbb{R}^n\to\mathbb{R}$ be locally semiconvex and subanalytic and
let $0\in\partial f(a)$. The following statements are equivalent.
\begin{enumerate}
 \item[(1)] $a$ is uniformly robustly Lyapunov stable, i.e.,
 uniformly Lyapunov stable with respect to $\mathcal{P}_{<\eta}$
 for some $\eta>0$.
 \item[(2)] For some $\eta>0$, $a$ is Lyapunov stable for
 every constant real matrix perturbation $p(t,x)=A(x-a)$
 with $\|A\|_{\mathrm{op}}<\eta$; the stability neighborhood
 may depend on $A$.
 \item[(3)] There exist $b,r>0$ with
 \[
       f(x)-f(a)\ge\frac b2\|x-a\|^2,\qquad x\in B(a,r).
 \]
 \item[(4)] $\gamma_f(a)>0$.
\end{enumerate}
Moreover, the equilibrium $a$ is uniformly Lyapunov stable with respect to
 the closed family $\mathcal{P}_{\le\eta}$ for every finite $0\le\eta<\gamma_f(a)$.
Conversely, uniform Lyapunov stability for $\mathcal{P}_{<\eta}$
with $\eta>0$ implies $\eta\le\gamma_f(a)$. Thus
\begin{equation}\label{eq:radius}
 \eta_{\mathrm{rob}}^*(a)=\max\{0,\gamma_f(a)\}.
\end{equation}
The same radius is obtained for the restricted families of
symmetric constant matrix perturbations, arbitrary constant
real matrix perturbations, and measurable time-dependent
matrix perturbations, with the indicated operator norm bounds.
\end{theorem}

\begin{proof}
The implication (1)$\Rightarrow$(2) and the equivalence
(3)$\Leftrightarrow$(4) are immediate.

\smallskip\noindent
\emph{(2)$\Rightarrow$(3) and necessity of the radius bound.}
For $0<\alpha<\eta$, take $A=-\alpha I$ and define
\[
 g_\alpha(x)=f(x)-\frac{\alpha}{2}\|x-a\|^2.
\]
The function $g_\alpha$ is locally semiconvex and subanalytic,
and the smooth sum rule gives
$\partial g_\alpha(x)=\partial f(x)-\alpha(x-a)$.
Thus the maximal subgradient trajectories of $g_\alpha$
coincide with those of \eqref{eq:system} for this perturbation.
Also $0\in\partial g_\alpha(a)$. By (2), $a$ is Lyapunov
stable for this autonomous system.
Theorem~\ref{thm:stable}, applied to $g_\alpha$, shows that
$a$ is a local minimizer of $g_\alpha$. Therefore
\[
       f(x)-f(a)\ge\frac{\alpha}{2}\|x-a\|^2
        \qquad (x\text{ sufficiently close to }a).
\]
This proves (3) and implies $\gamma_f(a)\ge\alpha$.
Letting $\alpha\uparrow\eta$ yields $\gamma_f(a)\ge\eta$.
This upper bound applies to all the stated perturbation
families, since each contains the negative scalar perturbations
used here.

\smallskip\noindent
\emph{(4)$\Rightarrow$(1) and sufficiency below the radius.}
Suppose that $\gamma_f(a)>0$ and fix a finite
$0\le\eta<\gamma_f(a)$. Choose finite constants
$\eta<c<\gamma_f(a)$ and $0<b<\gamma_f(a)$.
By Lemma~\ref{lem:exact-slope} and the growth condition,
there is $r>0$ such that
\begin{equation}\label{eq:radius-estimates}
 \mathfrak{m}_f(x)\ge c\|x-a\|,\qquad
 F(x)\ge\frac b2\|x-a\|^2
 \quad (x\in B(a,r)).
\end{equation}
Fix $t_0\ge0$, $p\in\mathcal{P}_{\le\eta}$ and a maximal
trajectory $x$ with initial value $x_0$. At almost every
time for which $x(t)\in B(a,r)$, write
\[
 v(t)=-\dot x(t)-p(t,x(t))\in\partial f(x(t)).
\]
Then \eqref{eq:p-bound} and \eqref{eq:radius-estimates}
give $\|p(t,x(t))\|\le(\eta/c)\|v(t)\|$.
By \eqref{eq:chain},
\begin{align}
 \frac{d}{dt}F(x(t))
 &=-\|v(t)\|^2-\langle v(t),p(t,x(t))\rangle\notag\\
 &\le-\left(1-\frac{\eta}{c}\right)\|v(t)\|^2
 \le0. \label{eq:common-lyapunov}
\end{align}
In particular, $F$ is a common Lyapunov function for the full
perturbation family, even when perturbations have no potential.

Fix $0<\varepsilon<r$. By continuity at $a$, choose
$0<\delta<\varepsilon$ so that
$F(x_0)<b\varepsilon^2/2$ whenever $\|x_0-a\|<\delta$.
If the trajectory from any such $x_0$ first reaches the sphere
of radius $\varepsilon$ at time $T<T_{\max}$, then
\eqref{eq:common-lyapunov} and \eqref{eq:radius-estimates}
yield
\[
 \frac b2\varepsilon^2\le F(x(T))\le F(x_0)
                     <\frac b2\varepsilon^2,
\]
a contradiction. Consequently $x(t)\in B(a,\varepsilon)$
on the maximal interval, and Proposition~\ref{prop:wellposed}
gives $T_{\max}=+\infty$. The choice of $\delta$ is independent
of the perturbation, its individual Lipschitz constants, and
the initial time. This proves uniform stability for
$\mathcal{P}_{\le\eta}$. Selecting a positive $\eta<\gamma_f(a)$
gives (1).

If $0<\gamma_f(a)<+\infty$, every positive radius below
$\gamma_f(a)$ is admissible and none greater than
$\gamma_f(a)$ is admissible. If $\gamma_f(a)=+\infty$, every
finite radius is admissible. If $\gamma_f(a)\le0$, the necessity
argument excludes every positive radius. This proves
\eqref{eq:radius}. The proof also applies to each restricted
matrix family: sufficiency follows by inclusion and necessity
by the scalar test above.
\end{proof}

\begin{remark}
Formula \eqref{eq:radius} is a supremum formula. Even when
$0<\gamma_f(a)<+\infty$, uniform stability at the threshold
$\eta=\gamma_f(a)$ is not asserted. The distinction between
uniform stability for the open family $\mathcal{P}_{<\gamma_f(a)}$
and uniform stability for $\mathcal{P}_{\le\gamma_f(a)}$ also matters.
Example~\ref{ex:boundary} below illustrates possible boundary
behavior.
\end{remark}

\section{Exponential stability, tangencies and examples}\label{sec:exp-tangency}

\subsection{Uniform exponential stability below the radius}

The exact slope moduli yield quantitative convergence estimates
for the perturbed flow. In the nonsmooth setting, obtaining an
exponential estimate proportional to the initial distance
requires an additional argument, since the initial energy need
not be bounded above by a quadratic function of that distance.

\begin{theorem}[Uniform exponential stability and finite length]\label{thm:exponential}
Let $f:\mathbb{R}^n\to\mathbb{R}$ be locally semiconvex and subanalytic and
suppose that $\gamma_f(a)>0$. Fix a finite $\eta\ge0$ with
$\eta<\gamma_f(a)$ and a rate
\[
             0<\lambda<\gamma_f(a)-\eta.
\]
Then there exist $r_0,b,C,K>0$, independent of
$p\in\mathcal{P}_{\le\eta}$, $t_0\ge0$ and $x_0\in B(a,r_0)$,
such that the maximal trajectory of \eqref{eq:system} is global.
For all $t\ge t_0$, it satisfies
\begin{align}
 0\le F(x(t))&\le F(x_0)e^{-2\lambda(t-t_0)},\label{eq:energy}\\
 \|x(t)-a\|&\le
     \sqrt{\frac{2F(x_0)}{b}}\,e^{-\lambda(t-t_0)},\label{eq:energy-dist}\\
 \int_t^\infty\|\dot x(s)\|\,ds
      &\le C\sqrt{F(x(t))}
       \le C\sqrt{F(x_0)}\,e^{-\lambda(t-t_0)},\label{eq:length}\\
 \|x(t)-a\|&\le K e^{-\lambda(t-t_0)}\|x_0-a\|.\label{eq:state}
\end{align}
In particular, $a$ is uniformly locally exponentially stable
with respect to $\mathcal{P}_{\le\eta}$. If $\gamma_f(a)=+\infty$,
every finite $\lambda>0$ is admissible for each fixed finite
$\eta\ge0$.
\end{theorem}

\begin{proof}
Time translation preserves the perturbation family: for every
$p\in\mathcal{P}_{\le\eta}$ and $t_0\ge0$, the map
$p_{t_0}(s,y)=p(t_0+s,y)$ belongs to $\mathcal{P}_{\le\eta}$.
It thus suffices to establish uniform estimates for $t_0=0$.

Let $\gamma=\gamma_f(a)$. Since $\lambda<\gamma-\eta$,
choose finite $b,c,\kappa>0$ with
\[
 0<b<\gamma,\qquad \eta<c<\gamma,\qquad
 0<\kappa^2<2\gamma,\qquad
     \left(1-\frac{\eta}{c}\right)\kappa^2\ge2\lambda.
\]
For finite $\gamma$, the left-hand side of the last inequality
approaches $2(\gamma-\eta)$ as $c\uparrow\gamma$ and
$\kappa^2\uparrow2\gamma$. If $\gamma=+\infty$, first fix
$c>\eta$ and then take $\kappa$ sufficiently large. By
Lemma~\ref{lem:exact-slope} and the growth condition, there
is $r>0$ such that
\begin{equation}\label{eq:exp-estimates}
 F(x)\ge\frac b2\|x-a\|^2,\qquad
 \mathfrak{m}_f(x)\ge c\|x-a\|,\qquad \mathfrak{m}_f(x)\ge\kappa\sqrt{F(x)}
 \quad (x\in B(a,r)).
\end{equation}
Shrink $r$ so that \eqref{eq:semiconvex} holds on an open
convex neighborhood of $\overline B(a,r)$ with constant
$M\ge0$. Denote
\[
             \theta_0=1-\frac{\eta}{c}>0,\qquad
             D=1+\frac{\eta}{c}.
\]
For a maximal solution $x$ and almost every $t$ with
$x(t)\in B(a,r)$, set
$v(t)=-\dot x(t)-p(t,x(t))\in\partial f(x(t))$.
Then
\begin{equation}\label{eq:v-estimates}
 \|p(t,x(t))\|\le\frac{\eta}{c}\|v(t)\|,\qquad
 \|\dot x(t)\|\le D\|v(t)\|.
\end{equation}
The chain rule yields
\begin{equation}\label{eq:energy-diff}
 \frac{d}{dt}F(x(t))=-\|v(t)\|^2-\langle v(t),p(t,x(t))\rangle
                   \le-\theta_0\|v(t)\|^2.
\end{equation}

\smallskip\noindent
\emph{Uniform localization.}
By continuity of $f$ at $a$, choose $0<r_0<r/2$ so that
$F(x_0)<\frac b2(r/2)^2$ for $x_0\in B(a,r_0)$.
As in the proof of Theorem~\ref{thm:radius}, a first exit
from $B(a,r/2)$ would contradict the nonincrease of the
energy in \eqref{eq:energy-diff} and its lower bound in
\eqref{eq:exp-estimates}. Thus every such trajectory stays
in $B(a,r/2)$ throughout its maximal interval, and
Proposition~\ref{prop:wellposed} makes it global. All
constants used in this argument are independent of $p$ and
the initial time. The estimates now apply along the whole
trajectory.

\smallskip\noindent
\emph{Energy decay and finite length.}
Equations \eqref{eq:exp-estimates} and \eqref{eq:energy-diff}
give
\[
 \frac{d}{dt}F(x(t))
 \le -\theta_0\mathfrak{m}_f(x(t))^2
 \le-\theta_0\kappa^2F(x(t))
 \le-2\lambda F(x(t))
 \quad\text{a.e.}
\]
By Gr\"onwall's inequality, this yields \eqref{eq:energy}.
The quadratic growth estimate gives \eqref{eq:energy-dist}.

While $F(x(t))>0$, \eqref{eq:energy-diff},
\eqref{eq:exp-estimates} and \eqref{eq:v-estimates} further
imply almost everywhere
\[
  -\frac{d}{dt}\sqrt{F(x(t))}
   \ge \frac{\theta_0\|v(t)\|^2}{2\sqrt{F(x(t))}}
   \ge\frac{\theta_0\kappa}{2}\|v(t)\|
   \ge\frac{\theta_0\kappa}{2D}\|\dot x(t)\|.
\]
If the energy reaches zero, quadratic growth and its
nonincrease imply that $x(t)=a$ thereafter.
Integrating over the positive-energy part of the trajectory
and taking the limit at its endpoint or at $+\infty$ gives
\eqref{eq:length} with $C=2D/(\theta_0\kappa)$.

\smallskip\noindent
\emph{Exponential stability in terms of the initial distance.}
Put $R(t)=\|x(t)-a\|^2$. Since $a$ is a local minimizer,
$0\in\partial f(a)$. Hypomonotonicity \eqref{eq:hypo} and
the perturbation bound yield
\[
 \frac12 R'(t)=-\langle v(t),x(t)-a\rangle
             -\langle p(t,x(t)),x(t)-a\rangle
             \le (M+\eta)R(t)\quad\text{a.e.}
\]
Hence
\begin{equation}\label{eq:R-upper}
             R(t)\le e^{2(M+\eta)t}R(0),\qquad t\ge0.
\end{equation}
Apply the semiconvex subgradient inequality
\eqref{eq:semiconvex} at $x(t)$ with comparison point $a$:
\[
 F(x(t))\le\langle v(t),x(t)-a\rangle+\frac M2 R(t).
\]
Substituting $v(t)=-\dot x(t)-p(t,x(t))$ and using
\eqref{eq:p-bound}, we obtain
\begin{equation}\label{eq:regularization}
 F(x(t))\le -\frac12 R'(t)
                   +\left(\eta+\frac M2\right)R(t)
                   \quad\text{a.e.}
\end{equation}
Since the energy is nonincreasing, integration on $[0,1]$
and \eqref{eq:R-upper} give
\begin{align*}
 F(x(1))
 &\le\int_0^1 F(x(s))\,ds\\
 &\le\frac12R(0)+\left(\eta+\frac M2\right)\int_0^1 R(s)\,ds\\
 &\le C_0R(0),\qquad
 C_0:=\frac12+\left(\eta+\frac M2\right)
                     \int_0^1 e^{2(M+\eta)s}\,ds .
\end{align*}
Using the energy differential estimate on $[1,t]$ and
quadratic growth, for $t\ge1$ we have
\[
  \|x(t)-a\|\le\sqrt{\frac{2C_0}{b}}\,
                    e^{-\lambda(t-1)}\|x_0-a\|.
\]
For $0\le t\le1$, \eqref{eq:R-upper} gives
$\|x(t)-a\|\le e^{(M+\eta)t}\|x_0-a\|$.
Combining the bounds yields \eqref{eq:state} with
\[
 K=e^\lambda\max\left\{e^{M+\eta},\sqrt{\frac{2C_0}{b}}\right\}.
\]
The constants depend only on the local data of $f$ at $a$,
$\eta$ and $\lambda$. Time translation gives the result for
arbitrary $t_0\ge0$.
\end{proof}

\begin{corollary}[Coincidence of stability radii]\label{cor:all-radii}
Under the assumptions of Theorem~\ref{thm:radius},
the three uniform stability radii satisfy
\begin{equation}\label{eq:all-radii}
 r_{\exp}(f,a)=r_{\mathrm{rob}}(f,a)=\eta_{\mathrm{rob}}^*(a)=\max\{0,\gamma_f(a)\}.
\end{equation}
The same formula holds for the restricted matrix families
of Theorem~\ref{thm:radius}.
\end{corollary}

\begin{proof}
The upper bound for all three radii follows from
\eqref{eq:inequality-radii} and Theorem~\ref{thm:radius}.
If $\gamma_f(a)\le0$, they are all zero. If $\gamma_f(a)>0$,
Theorem~\ref{thm:exponential} gives uniform local exponential
stability for every finite $0\le\eta<\gamma_f(a)$; taking the
supremum gives $r_{\exp}(f,a)\ge\gamma_f(a)$, including the
case $\gamma_f(a)=+\infty$. The same exponential estimates
apply to each restricted matrix family, and the scalar tests
in Theorem~\ref{thm:radius} give the same upper bound.
\end{proof}

\begin{remark}[Sharpness of the rate threshold]\label{rem:sharp-rate}
The threshold $\gamma_f(a)-\eta$ in Theorem~\ref{thm:exponential}
is sharp as a uniform guarantee over the class of functions.
Indeed, let $\gamma>0$, $f(x)=\frac{\gamma}{2}\|x\|^2$,
$a=0$ and $p(t,x)=-\eta x$, where $0\le\eta<\gamma$.
Then $\gamma_f(0)=\gamma$ and the trajectories are
\[
       x(t)=e^{-(\gamma-\eta)(t-t_0)}x_0.
\]
For any nonzero initial state, no exponential estimate of the
form \eqref{eq:state} with rate $\lambda>\gamma-\eta$ can
hold for all $t\ge t_0$ and any finite $K$.
This does not assert that the endpoint rate is attained for
every locally semiconvex subanalytic function.
\end{remark}

\subsection{Tangency characterization of the robustness radius}

We recall the tangency set of $f$ relative to $a$ and its
associated set of tangency pairs (see \cite{Ha2017,Pham2020}):
\begin{align*}
 \Gamma(f,a)&=\{x\in\mathbb{R}^n\setminus\{a\}:
                  \exists\mu\in\mathbb{R},\ \mu(x-a)\in\partial f(x)\},\\
 T(f,a)&=\{(x,\mu)\in(\mathbb{R}^n\setminus\{a\})\times\mathbb{R}:
                           \mu(x-a)\in\partial f(x)\}.
\end{align*}
Tangency pairs give a geometric description of the quadratic
growth modulus and hence of the robustness radius, even at
critical points that are not local minimizers.

\begin{theorem}[Tangency characterization]\label{thm:tangency}
Let $f:\mathbb{R}^n\to\mathbb{R}$ be locally semiconvex and subanalytic and
let $0\in\partial f(a)$. For sufficiently small $r>0$ put
\[
 h(r):=\min_{\|x-a\|=r}(f(x)-f(a)),\qquad
 \mu_*(r):=\min_{\substack{(x,\mu)\in T(f,a)\\
                            \|x-a\|=r}}\mu.
\]
Both minima are attained, and $h$ is continuously differentiable
for all sufficiently small $r>0$. Furthermore,
\begin{equation}\label{eq:tangency-energy}
 \gamma_f(a)=
  \liminf_{\substack{x\to a\\x\in\Gamma(f,a)}}
          \frac{2(f(x)-f(a))}{\|x-a\|^2}
\end{equation}
and
\begin{equation}\label{eq:tangency-mult}
 \gamma_f(a)=
   \liminf_{\substack{(x,\mu)\in T(f,a)\\x\to a}}\mu
   =\lim_{r\downarrow0}\mu_*(r)
   =\lim_{r\downarrow0}\frac{h'(r)}{r}.
\end{equation}
These identities hold in $(-\infty,+\infty]$.
Consequently, the positive part of each expression is the
common robustness radius in \eqref{eq:all-radii}.
\end{theorem}

\begin{proof}
Write $\gamma=\gamma_f(a)$ and $F=f-f(a)$. Restricting to a
sufficiently small closed ball about $a$, both $f$ and
$\operatorname{gph}\partial f$ are globally subanalytic, and $\partial f$
is bounded on the ball. Since $0\in\partial f(a)$,
\eqref{eq:semiconvex} gives $F(x)\ge-\frac M2\|x-a\|^2$
near $a$, so $\gamma\ge-M$. The spherical minimum $h(r)$ is
attained by compactness, is subanalytic, and is $C^1$ for all
sufficiently small $r>0$. Since $h(r)\to0$ and $h'(r)/r$
has an extended limit by definable monotonicity,
l'H\^opital's rule gives
\begin{equation}\label{eq:h-ratio}
   \gamma=\lim_{r\downarrow0}\frac{2h(r)}{r^2}
                =\lim_{r\downarrow0}\frac{h'(r)}{r}.
\end{equation}
For a minimizer $x_r$ on the sphere of radius $r$,
Fermat's rule applied to $F(\cdot)-h(\|\cdot-a\|)$
gives, as in \eqref{eq:sphere-subgrad},
\[
          \frac{h'(r)}{r}(x_r-a)\in\partial f(x_r).
\]
In particular, $x_r\in\Gamma(f,a)$. Since the spherical
minimizers achieve $h(r)$, this proves \eqref{eq:tangency-energy}.
The set of tangency pairs over each such sphere is nonempty
and compact: closedness and local boundedness of the
subdifferential give closedness and boundedness of the
pairs for fixed positive $r$. The definable minimum
$\mu_*(r)$ is therefore attained and satisfies
$\mu_*(r)\le h'(r)/r$.

By definable selection and piecewise $C^1$ regularity, there
is a subanalytic $C^1$ curve $z(r)$, for all sufficiently
small $r>0$, with
\[
     \|z(r)-a\|=r,\qquad
          \mu_*(r)(z(r)-a)\in\partial f(z(r)).
\]
After shrinking the interval, $F\circ z$ is $C^1$ and
$\mu_*$ is continuous. The chain rule and differentiation of
$\|z(r)-a\|^2=r^2$ yield
\[
  (F\circ z)'(r)=\mu_*(r)\langle z(r)-a,z'(r)\rangle
                       =r\mu_*(r).
\]
Initially the chain rule holds almost everywhere; continuity
on the chosen interval gives the equality everywhere.
By definable monotonicity, $\mu_*$ has an extended limit
as $r\downarrow0$. Since $z(r)\to a$, l'H\^opital's rule
again gives
\[
 \gamma\le\lim_{r\downarrow0}\frac{2F(z(r))}{r^2}
      =\lim_{r\downarrow0}\mu_*(r)
      \le\lim_{r\downarrow0}\frac{h'(r)}{r}=\gamma.
\]
The lower bound $\gamma\ge-M$ excludes a limit of
$-\infty$. In view of
\[
 \liminf_{\substack{(x,\mu)\in T(f,a)\\x\to a}}\mu
           =\liminf_{r\downarrow0}\mu_*(r),
\]
this proves \eqref{eq:tangency-mult}, including $+\infty$.
The radius formula follows from Corollary~\ref{cor:all-radii}.
\end{proof}

Suppose additionally that $f$ is semialgebraic and $a$ is a
strict local minimizer. For sufficiently small $\varepsilon>0$,
let $\Gamma_1,\ldots,\Gamma_p$ be the connected components of
$\Gamma(f,a)\cap(B(a,\varepsilon)\setminus\{a\})$.
Following \cite[Lemma~3.1]{Pham2020}, the tangency functions
$f_k(r)=f(x)$ for $x\in\Gamma_k$ with $\|x-a\|=r$ are
well-defined for sufficiently small $r>0$. They admit
expansions
\[
 f_k(r)=f(a)+a_k r^{\alpha_k}+o(r^{\alpha_k}),
                \qquad a_k>0,\quad\alpha_k>0.
\]
Let
\[
 \alpha_*:=\max_{1\le k\le p}\alpha_k,\qquad
 a_*:=\min\{a_k:\alpha_k=\alpha_*\}>0.
\]
Here $\alpha_*$ is the tangency exponent at the isolated
local minimizer (cf.\ \cite[Theorem~4.2 and Corollary~4.1]{Pham2020}).

\begin{corollary}[Tangency exponent formula]\label{cor:tangency-exp}
Suppose that $f$ is semialgebraic and $a$ is a strict local
minimizer of $f$. With $\alpha_*$ and $a_*$ as above,
the common robustness radius equals
\begin{equation}\label{eq:tangency-exp}
 \eta_{\mathrm{rob}}^*(a)=r_{\mathrm{rob}}(f,a)=r_{\exp}(f,a)=
 \begin{cases}
 +\infty,&\alpha_*<2,\\
 2a_*,&\alpha_*=2,\\
 0,&\alpha_*>2.
 \end{cases}
\end{equation}
In particular, uniform robust Lyapunov stability holds if and
only if $\alpha_*\le2$, also for the restricted symmetric
constant matrix perturbations.
\end{corollary}

\begin{proof}
By \cite[Lemma~3.2 and the proof of Theorem~4.2]{Pham2020}, the
minimum of $f$ on a small sphere agrees with the minimum of
the tangency functions. The definitions of $\alpha_*,a_*$
give
\[
 \min_{\|x-a\|=r}f(x)=f(a)+a_*r^{\alpha_*}(1+o(1)).
\]
Therefore
\[
 \gamma_f(a)=\lim_{r\downarrow0}
  \frac{2\left(\min\limits_{\|x-a\|=r}f(x)-f(a)\right)}{r^2}
          =\lim_{r\downarrow0}2a_*r^{\alpha_*-2}(1+o(1)).
\]
The last limit is $+\infty$, $2a_*$ or $0$, respectively,
according as $\alpha_*<2$, $\alpha_*=2$ or $\alpha_*>2$.
Since $\gamma_f(a)\ge0$ at a local minimizer,
Corollary~\ref{cor:all-radii} gives the claimed radii and
the assertion for restricted perturbation families.
\end{proof}

\subsection{Examples}

\begin{example}[Three types of robustness radii]\label{ex:three}
For the functions $f(x)=x^4$, $f(x)=x^2$ and $f(x)=|x|$
on $\mathbb{R}$, the origin is a strict local minimizer. Their lower
quadratic growth moduli are, respectively, $0$, $2$ and
$+\infty$. Consequently, by Corollary~\ref{cor:all-radii}
their robustness radii take precisely these values. Thus
asymptotic stability of the nominal subgradient flow does
not by itself imply a positive robustness radius.
\end{example}

\begin{example}[Behavior at the boundary radius]\label{ex:boundary}
Consider the functions on $\mathbb{R}$
\[
 f_+(x)=\tfrac12x^2+x^4,\qquad
 f_-(x)=\tfrac12x^2-x^4+x^6.
\]
Both are locally semiconvex and semialgebraic, with
$\gamma_{f_+}(0)=\gamma_{f_-}(0)=1$. Thus all three radii
in \eqref{eq:all-radii} equal $1$ for both functions.
Their boundary behavior, however, differs.

For $f_+$ and every $p\in\mathcal{P}_{\le1}$, we have
\[
 \frac12\frac{d}{dt}|x(t)|^2
 =-x(t)^2-4x(t)^4-x(t)p(t,x(t))
 \le -4|x(t)|^4 \quad\text{a.e.}
\]
The maximal solution is bounded and hence global.
Integrating the differential inequality while $x(t)\ne0$,
and using uniqueness if it reaches zero, yields
\[
  |x(t)|\le
 \frac{|x_0|}{\sqrt{1+8(t-t_0)|x_0|^2}},\qquad t\ge t_0.
\]
In particular, the origin is uniformly locally asymptotically
stable even with respect to the closed family $\mathcal{P}_{\le1}$.

For $f_-$, every fixed scalar linear perturbation $p(t,x)=Ax$
with $|A|<1$ gives a strict local minimum at zero of
$f_-(x)+Ax^2/2$, and hence an asymptotically stable equilibrium
by Theorem~\ref{thm:asymptotic}. Nevertheless, uniform Lyapunov
stability for $\mathcal{P}_{<1}$ fails even within this scalar
linear family. Indeed, let $A=-1+\mu$ for $0<\mu<1/2$.
The perturbed equation is
\[
             \dot x=x(-\mu+4x^2-6x^4).
\]
Its two positive nonzero equilibria have squared values
\[
 y_-(\mu)=\frac{4-\sqrt{16-24\mu}}{12},
 \qquad
 y_+(\mu)=\frac{4+\sqrt{16-24\mu}}{12}.
\]
As $\mu\downarrow0$, $y_-(\mu)\to0$ and $y_+(\mu)\to2/3$.
For any $\delta>0$, choose $\mu$ sufficiently small and
$x_0\in(\sqrt{y_-(\mu)},\min\{\delta,1/4\})$.
The vector field is positive on the interval $[x_0,1/4]$,
so the trajectory reaches $1/4$ in finite time.
This precludes any common stability neighborhood for
$\varepsilon=1/4$.

The two examples distinguish stability for each fixed
perturbation from uniform stability over a family, and
show that equality of the robustness radii does not
determine stability at the boundary magnitude.
\end{example}

\begin{example}[A nonsmooth and locally nonconvex objective]\label{ex:nonconvex}
Consider $f:\mathbb{R}^2\to\mathbb{R}$ defined by
\[
          f(x,y)=\frac12(x^2+y^2)+\max\{0,\,|y|-x^2\}.
\]
Equivalently,
\[
 f(x,y)=\max\left\{\tfrac12(x^2+y^2),\
                 -\tfrac12x^2+\tfrac12y^2+y,\
                 -\tfrac12x^2+\tfrac12y^2-y\right\}.
\]
Thus $f$ is semialgebraic and locally semiconvex: adding
$\frac12(x^2+y^2)$ makes each quadratic in the maximum
convex. It is not differentiable at the origin; indeed,
$f(0,y)=y^2/2+|y|$. Moreover, it is not convex on any
neighborhood of the origin. In the open region $y>x^2$,
it coincides with $-\frac12x^2+\frac12y^2+y$, which has
negative second derivative in the $x$-direction.

Writing $z=(x,y)$ and $a=(0,0)$, we have
$f(z)\ge\frac12\|z\|^2$ for every $z$, with equality
when $y=0$. In particular, $a$ is a strict local minimizer
and
\[
 \gamma_f(a)=1,\qquad
 \eta_{\mathrm{rob}}^*(a)=r_{\mathrm{rob}}(f,a)=r_{\exp}(f,a)=1 .
\]
By Theorem~\ref{thm:exponential}, for every finite
$0\le\eta<1$, every $0<\lambda<1-\eta$, and every
$p\in\mathcal{P}_{\le\eta}$, the perturbed subgradient trajectory
starting sufficiently close to $a$ obeys
\[
    \|z(t)\|\le K e^{-\lambda(t-t_0)}\|z_0\|,
     \qquad t\ge t_0.
\]
In particular, the theorem applies to the perturbation
\[
       p(t,z)=\eta
           \begin{pmatrix}0&-1\\1&0\end{pmatrix}z.
\]
For $\eta>0$, the matrix is nonsymmetric and this vector
field has no scalar potential. The bound also applies
uniformly to arbitrary measurable matrix perturbations of
operator norm at most $\eta$ and to nonlinear regular
perturbations of the same size.

For the upper bound, if $\eta>1$ choose $1<\alpha<\eta$
and test $p(t,z)=-\alpha z$. The tilted function
$f(z)-\frac{\alpha}{2}\|z\|^2$ restricted to the $x$-axis
is $\frac{1-\alpha}{2}x^2$, so the origin is not a local
minimizer. By Theorem~\ref{thm:stable} the perturbed
equilibrium is not Lyapunov stable. This confirms the
exactness of the radius for a nonsmooth objective which
is nonconvex arbitrarily close to the equilibrium.
\end{example}

\begin{example}[The role of subanalyticity]\label{ex:non-subanalytic}
Consider the function $f:\mathbb{R}\to\mathbb{R}$ given by
\[
 f(x)=
 \begin{cases}
 x^2\bigl(\frac{11}{10}+\sin(\log|x|)\bigr), & x\ne0,\\
 0,&x=0.
 \end{cases}
\]
It is continuously differentiable, with $f'(0)=0$. More explicitly,
if $B(s):=\frac{11}{5}+2\sin s+\cos s$, then, for $x\ne0$,
\[
 f'(x)=xB(\log|x|),\qquad
 f''(x)=\frac{11}{5}+\sin(\log|x|)+3\cos(\log|x|).
\]
The second derivative is bounded on $\mathbb{R}\setminus\{0\}$.
By the mean value theorem on each side of the origin and continuity
of $f'$ at the origin, $f'$ is globally Lipschitz. Thus $f$ is
$C^{1,1}$ and semiconvex. However, $f$ is not subanalytic near zero:
the quotient $f(x)/x^2$ on $x>0$ has no limit as $x\downarrow0$,
contrary to the one-variable monotonicity property that would follow
from subanalyticity of $f$ near zero.

Since $f(x)\ge x^2/10$, the origin is a strict local minimizer,
and
\[
       \gamma_f(0)=
       \liminf_{x\to0,\;x\ne0}\frac{2f(x)}{x^2}
        =\frac15.
\]
But $B$ is periodic and its minimum and maximum are
$\frac{11}{5}-\sqrt5<0$ and $\beta:=\frac{11}{5}+\sqrt5$,
respectively. Consequently there are $x_j>0$ tending to zero such
that $B(\log x_j)=0$, hence $f'(x_j)=0$.
As $\partial f(x)=\{f'(x)\}$, these critical points show that
\[
 \liminf_{x\to0,\;x\ne0}\frac{\mathfrak{m}_f(x)}{|x|}=0,\qquad
 \liminf_{x\to0,\;x\ne0}\frac{\mathfrak{m}_f(x)^2}{f(x)-f(0)}=0.
\]
In particular, neither exact slope identity in
Lemma~\ref{lem:exact-slope} holds, and $\partial f$ is not strongly
metrically subregular at $(0,0)$ despite positive quadratic growth.
Moreover, the constant trajectories $x(t)=x_j$ preclude
asymptotic stability of the origin for the unperturbed flow.
Since the zero perturbation belongs to every $\mathcal{P}_{\le\eta}$,
it follows that $r_{\mathrm{rob}}(f,0)=r_{\exp}(f,0)=0$.

The Lyapunov robustness radius is different in this example.
For $0\le\eta<\beta$, fix any $\varepsilon>0$ and choose
$0<r<\varepsilon$ with $B(\log r)=\beta$.
By continuity, $B(\log|x|)>\eta$ whenever $|x|$ is sufficiently
close to $r$. For all $p\in\mathcal{P}_{\le\eta}$ the solutions of
\eqref{eq:system} satisfy, almost everywhere on this neighborhood,
\[
 \frac12\frac{d}{dt}|x(t)|^2
 \le -\bigl(B(\log|x(t)|)-\eta\bigr)|x(t)|^2<0.
\]
The first-exit argument therefore confines every trajectory starting
in $(-r,r)$ to that interval, independently of the perturbation and
initial time. Proposition~\ref{prop:wellposed} applies without
subanalyticity and gives global existence. This proves uniform
Lyapunov stability for $\mathcal{P}_{\le\eta}$ for all $\eta<\beta$.

Conversely, for $\eta>\beta$ choose $\beta<\alpha<\eta$
and take $p(t,x)=-\alpha x$. For positive $x$,
$\dot x=x(\alpha-B(\log x))\ge(\alpha-\beta)x$, so a trajectory
from any positive initial point cannot remain in an arbitrarily
small bounded neighborhood of zero for all time. Thus the origin
is not Lyapunov stable for this perturbation. We obtain the exact
radii
\[
 \eta_{\mathrm{rob}}^*(0)=\frac{11}{5}+\sqrt5,\qquad
 \gamma_f(0)=\frac15,\qquad
 r_{\mathrm{rob}}(f,0)=r_{\exp}(f,0)=0 .
\]
Hence local semiconvexity alone does not suffice for the exact
radius formula of Theorem~\ref{thm:radius}, for the coincidence
of radii in Corollary~\ref{cor:all-radii}, or for the characterization
of asymptotic stability in Theorem~\ref{thm:asymptotic}.
\end{example}

\subsection*{Declaration of generative AI use}
The authors used ChatGPT (OpenAI) to assist with literature searches,
the exploration of proof strategies and examples, the drafting and revision
of mathematical exposition, and the preparation and formatting of the
manuscript and its bibliography. The authors assume responsibility for all content.

\begingroup
\renewcommand{\baselinestretch}{1.0}

\endgroup

\end{document}